\documentclass[12pt, reqno]{amsart}
\usepackage{times}
\usepackage{amssymb,latexsym,amsmath,amsfonts, eucal}
\usepackage[dvipsnames,svgnames,table]{xcolor}

\numberwithin{equation}{section}

\usepackage{geometry}
\newtheorem{theorem}{Theorem}[section]
\newtheorem{proposition}[theorem]{Proposition}
\newtheorem{lemma}[theorem]{Lemma}
\newtheorem{remark}[theorem]{Remark}
\newtheorem{definition}[theorem]{Definition}
\newtheorem{corollary}[theorem]{Corollary}
\DeclareMathOperator{\D}{\mathbb{D}}

\DeclareMathOperator{\Span}{span}

\newcommand{\C}{\mathbb{C}}

\title [Sub-Bergman spaces and the Cowen- Douglas class]{ Sub-Bergman spaces and the Cowen-Douglas class}

\numberwithin{equation}{section}

\begin{document}

\author[ Keshari]{Dinesh Kumar Keshari}

\address{
	School of Mathematical Sciences\\
	National Institute of Science Education and Research Bhubaneswar, 752050\\
	1\\
	India}

\email{dinesh@niser.ac.in}

\author[  Mahapatra]{Subhankar Mahapatra}

\address{
	School of Mathematical Sciences\\
	National Institute of Science Education and Research Bhubaneswar, 752050\\
	1\\
	India}

\email{subhankar@niser.ac.in, subhankarmahapatra95@gmail.com}
\author[  Sahu]{Amlan Kumar Sahu}

\address{
	School of Mathematical Sciences\\
	National Institute of Science Education and Research Bhubaneswar, 752050\\
	1\\
	India}

\email{amlankumar.sahu@niser.ac.in}

\date{}

\dedicatory{}

\begin{abstract}
This paper studies sub-Bergman spaces in connection with the Cowen-Douglas class of operators.  Let $b$ be a non-constant function in the closed unit ball of $H^\infty$, the Banach algebra of bounded holomorphic functions on the open unit disk $\mathbb{D}$, and let $A(b)$ and $A(\overline{b})$ denote the sub-Bergman spaces associated with $b$. We establish several structural properties of  $A(b)$ and $A(\overline{b})$. In particular, we show that the reproducing kernel functions of the Bergman space belong to $A(b)$ and $A(\overline{b})$ and that their linear span is dense in these spaces. We also study the operators $$Y_b:= M_z \arrowvert A(b)\hspace{.3cm} \mbox{and}\hspace{.3cm} X_b:= M_z^* \arrowvert A(b),$$ where $M_z$ is the multiplication operator on the Bergman space. We prove that $Y_b^*$ and $X_b$ belong to the Cowen-Douglas class $B_1(\mathbb{D})$. Moreover, we compute the curvature of the Hermitian holomorphic line bundle associated with the operator $Y_b^*$, leading to a characterization of $Y_b$ up to unitary equivalence. As an application, we characterize the operators \(Y_{B}\) up to unitary equivalence in terms of the zeros of $B^{\prime }$, where $B$ is a finite Blaschke product. We also obtain a necessary condition for the unitary equivalence of operators $Y_{b}$ in terms of the angular derivative of $b$, where $b$ belongs to a subalgebra of the disk algebra $A(\mathbb{D})$. Finally, we compute the curvature of the Hermitian holomorphic line bundle associated with the operator $X_{z^n}$, for $n\geq 1$. As a consequence, we show that $X_{z^n}$ and $X_{z^m}$ are unitarily equivalent if and only if $m=n$. Furthermore, we show that for any $n, m \in \mathbb{N}$, the operators $X_{z^n}$ and $Y^*_{z^m}$ are not unitarily equivalent.
\end{abstract}

\maketitle

\section{Introduction}

Zhu introduced \cite{MR1406688} the sub-Bergman Hilbert spaces of holomorphic functions on the open unit disk $\mathbb{D}$ as a Bergman space analogue of de Branges-Rovnyak spaces. In a recent paper \cite{DBCD}, a connection between the de Branges-Rovnyak spaces and the Cowen-Douglas class of operators has been studied. Although the theory of de Branges-Rovnyak spaces is well developed (see \cite{MR3497010}, \cite{MR3617311}, and \cite{MR1289670}), the structure and properties of sub-Bergman spaces remain relatively unexplored. At first glance, it appears that many results from de Branges–Rovnyak spaces should extend to sub-Bergman spaces. However, it has been observed that proofs of such extensions often require fundamentally different techniques. This distinction arises from the underlying geometry of the spaces: Hardy space methods rely  on the arc length measure on the unit circle, whereas Bergman space techniques deals with area measure on the unit disk. The theory of sub-Bergman spaces has recently attracted increasing attention. Recent developments include the study of the density of polynomials \cite{MR3834828}, the complete Nevanlinna-Pick property \cite{MR4814529, MR4973193}, and vector-valued sub-Bergman spaces \cite{MR4973808}. Despite these advances, many fundamental questions concerning the structure of sub-Bergman spaces and the operator theory associated with them remain open. Motivated by these developments, the present paper investigates several structural properties of sub-Bergman spaces of holomorphic functions on $\mathbb{D}$ and studies certain operators acting on these spaces.\\ 
Let $L^2(\mathbb{D})$ denotes the Hilbert space of square integrable functions on $\mathbb{D}$ with respect to the normalized area measure $dA$. The Bergman space $L^2_a$ is a closed subspace of $L^2(\mathbb{D})$ consisting of holomorphic functions on $\mathbb{D}$. $L^2_a$ is a reproducing kernel Hilbert space with the reproducing kernel 
$$
k_\omega(z) =k(z,\omega) = \frac{1}{(1-z \overline{\omega})^2}, \quad z,~ \omega \in \mathbb{D}.
$$
The Bergman projection $P:L^2(\mathbb{D})\to L^2_a$ is given by
\begin{equation}\label{Int Bergman projection}
(Pf)(z) = \int_{\mathbb{D}} \frac{f(\omega)}{(1-z \overline{\omega})^2} \, dA(\omega), \quad z \in \mathbb{D}.
\end{equation}
Let $b$ be a non-constant function in the closed unit ball $(H^\infty)_1$ of the Banach algebra $H^\infty$ of bounded holomorphic functions on $\mathbb{D}$. The sub-Bergman space $A(b)$ is defined as the range of the operator $(I - T_b T_b^*)^{1/2} : L^2_a \to L^2_a$, where $T_b$ is the Toeplitz operator on $L^2_a$. The space $A(b)$ is a reproducing kernel Hilbert space with the following inner product
$$ 
\big\langle (I - T_b T_b^*)^{1/2} f, \, (I - T_b T_b^*)^{1/2} g \big\rangle_{A(b)} := \langle f, g \rangle_{L^2_a}, \quad f,~ g \in L^2_a\ominus \ker(I - T_b T_b^*)^{1/2},$$
and the reproducing kernel 
$$
k^b(z,\omega) = \frac{1 - b(z)\overline{b(\omega)}}{(1 - z\overline{\omega})^2}, \quad z,~ \omega \in \mathbb{D}.
$$
In an analogous manner, the companion space $A(\overline{b})$ is defined as the range of the operator $(I - T_b^* T_b)^{1/2}$. Although sub-Bergman spaces can be defined for any $b\in (H^\infty)_1$, throughout this paper we assume that $b$ is a non-constant function in $(H^\infty)_1$.\\
A major difficulty in studying the sub-Bergman spaces $A(b)$ and $A(\overline b)$ is the lack of an explicit description of their inner products.  It is known that for any  $b\in(H^\infty)_1$ the spaces $A(b)$ and $A(\overline{b})$ are norm equivalent (see, \cite{MR3834828}, \cite{MR2262497}). Moreover, if $b$ is a finite Blaschke product, then $A(b)=A(\overline{b})=H^2$, where $H^2$ is the Hardy-Hilbert space of holomorphic functions on $\mathbb{D}$ (see, \cite{MR1990528}).  Zhu obtained in \cite{MR1406688} an integral representation for functions in $A(\overline{b})$ and proved that every function in $H^\infty$ belongs to sub-Bergman spaces $A(b)$ and $A(\overline{b})$. In \cite{MR3834828}, Chu refined this integral representation and obtained analogous representation for $A(\overline{b})$. This allows us to establish several function-theoretic properties of sub-Bergman spaces. In particular, we obtain a necessary and sufficient condition for sub-Bergman spaces $A(b_1)$ and $A(b_2)$ to be norm-equivalent. We also show that $A(b)$ is invariant under the difference quotient operator $R_\omega$ for every $\omega \in \mathbb{D}$. The difference quotient operator $R_{\omega}$ is defined as follows
$$
(R_\omega f)(z) = \begin{cases}
\frac{f(z)-f(\omega)}{z- \omega} & z \neq \omega, \\
f'(\omega) & z = \omega.
\end{cases}
$$

 We also prove that the reproducing kernel functions of the Bergman space belong to sub-Bergman spaces $A(b)$ and $A(\overline{b})$. This provides a concrete family of functions in these spaces and leads to the following density result. 
 
{\itshape
The reproducing kernel functions $k_\omega$ of the Bergman space $L^2_a$ belong to the sub-Bergman spaces $A(b)$ and $A(\overline{b})$ for every $\omega\in\mathbb{D}$, and $\Span\{k_\omega :\omega\in\mathbb{D}\}$ is dense in both spaces. }

Furthermore, Zhu established in \cite{MR1406688} that the sub-Bergman space $A(b)$ is invariant under  the multiplication operator $M_z$ and its adjoint $M_z^*$. We turn our attention to the restrictions of these operators to $A(b)$, which we denote by
\begin{equation*}\label{Operator defn}
    Y_b := M_z \arrowvert{A(b)} \quad \text{and} \quad X_b := M_z^* \arrowvert{A(b)}.
\end{equation*}

The invariance of $A(b)$ under $M_z$ ensures that $Y_{b}$ is a bounded operator 
on $A(b)$. Furthermore, by adapting techniques from the theory of de 
Branges--Rovnyak spaces \cite[Theorem 18.13]{MR3617311} to the $A(b)$ setting, it follows that $X_{b}$ is a 
contraction on $A(b).$

A natural question is whether there is an explicit relationship between $Y_b$ and $X_b$. Although one might naively expect an adjoint relation of the form $X_b = Y_b^*$, this identity does not hold because the inner product on $A(b)$ differs significantly from the inner product of $L^2_a$. Consequently, we must investigate these two operators separately. One of the problems in operator theory is to determine when two operators are unitarily equivalent. In this direction, Cowen and Douglas introduced in \cite{MR501368} a class of operators to study unitary equivalence. Recall that an operator $T$ on a separable Hilbert space $\mathcal{H}$ belongs to the Cowen-Douglas class $B_n(\Omega)$ for a bounded domain $\Omega \subset \mathbb{C}$ and a positive integer $n$ if the following assertions hold:
\begin{enumerate}
    \item $\text{dim} \ker(T - \omega I) = n$ for all $\omega \in \Omega$.
    \item $\overline{\text{span}}\{\ker (T - \omega I):\omega \in \Omega \} = \mathcal{H}$.
    \item $\text{ran}(T - \omega I) = \mathcal{H}$ for all $\omega \in \Omega$.
\end{enumerate}
Such operators naturally give rise to Hermitian holomorphic vector bundles. In the case where $n = 1$, we get a Hermitian holomorphic line bundle. Specifically, for an operator $T \in B_1(\Omega)$,  the fiber at each point $\omega \in \Omega$ is given by
$$
E_T(\omega) := \{\omega\} \times \ker(T - \omega I).
$$
The assignment $\omega \mapsto E_T(\omega)$ then defines a Hermitian holomorphic line bundle over $\Omega$, denoted by
$$
E_T := \bigcup_{\omega \in \Omega} E_T(\omega).
$$
Let $\gamma_T : \Omega \to \mathcal{H}$ be a non zero holomorphic function such that $\gamma_T(\omega)$ belongs to $\ker(T - \omega I)$ for each $\omega \in \Omega$. The curvature of the line bundle $E_T$ is  given by the  formula
\begin{equation}\label{curvature formula}
\mathcal{K}_T(\omega) = \frac{\partial^2}{\partial \omega \partial \bar{\omega}} \log \|\gamma_T(\omega)\|^2 d\overline{\omega}\wedge d\omega.
\end{equation}
A fundamental result of Cowen and Douglas establishes that two operators in $B_1(\Omega)$ are unitarily equivalent if and only if the curvatures of their associated line bundles coincide for every $\omega \in \Omega$. In the present work, we focus specifically on the case where $n = 1$ and the underlying domain is the open unit disk $\Omega = \mathbb{D}$. In particular, we prove the following  result.

{\itshape
For any function $b\in (H^\infty)_1$, the operators $Y_b^*$ and $X_b$ belong to the Cowen-Douglas class $B_1(\mathbb{D})$.}

We compute the curvature of the Hermitian holomorphic line bundle associated with the operator $Y_b^*$, leading to a characterization of $Y_b$ up to unitary equivalence. As an application, we characterize the operators \(Y_{B}\) up to unitary equivalence in terms of the zeros of $B^{\prime }$, where $B$ is a finite Blaschke product. Furthermore, under an additional condition on $B$, we provide an alternative characterization based on the zeros of $B$.  Finally, we compute the curvature of the Hermitian holomorphic line bundle associated with the operator $X_{z^n}$, for $n\geq 1$. As a consequence, we show that $X_{z^n}$ and $X_{z^m}$ are unitarily equivalent if and only if $m=n$. Furthermore, we show that for any $n, m \in \mathbb{N}$, the operators $X_{z^n}$ and $Y^*_{z^m}$ are not unitarily equivalent.

We now summarize the content of this paper. In Section \ref{Structural properties}, we discuss several structural properties of the sub-Bergman spaces $A(b)$ and $A(\overline{b})$. In particular, we show that the reproducing kernel functions of the Bergman space belong to $A(b)$ and $A(\overline{b})$ and that their linear span is dense in these spaces. In Section \ref{Yb operator}, we show that the operator $Y_b^*$ belongs to the Cowen-Douglas class $B_1(\mathbb{D})$. We also obtain an explicit condition for the unitary equivalence of two such operators and establish its connection with Carathéodory angular derivatives. In Section \ref{Xb operator}, we show that the operator $X_b$ belongs to the Cowen-Douglas class $B_1(\mathbb{D})$ and discuss the unitary equivalence of the operators $X_{z^n}$ for $n\in \mathbb{N}$. Finally, we show that for any $n, m \in \mathbb{N}$, the operators $X_{z^n}$ and $Y^*_{z^m}$ are not unitarily equivalent.




\section{Structural properties}
\label{Structural properties}

In this section, we investigate several structural properties of the spaces $A(b)$ and $A(\overline{b})$. The results established here will play a crucial role in our study of the operators $Y_b$ and $X_b$ on sub-Bergman spaces in the following sections. We begin by recalling the norm equivalence of $A(b)$ and $A(\overline{b})$ from \cite[Theorem 1.1]{MR3834828}.

\begin{proposition}\label{thm:norm-equiv}
For any $b \in (H^\infty)_1$, the spaces $A(\overline{b})$ and $A(b)$ are norm equivalent. Moreover, for any $f \in A(\overline{b})$, the following norm inequality holds 
$$\|f\|_{A(b)} \leq \|f\|_{A(\overline{b})}\leq \sqrt{2}~\|f\|_{A(b)}.$$
\end{proposition}

We now turn our attention to the integral representation of functions in the spaces $A(b)$ and $A(\overline{b})$. Due to the norm equivalence of $A(b)$ and $A(\overline{b})$, any integral representation established for $A(\overline{b})$ naturally induces a corresponding representation for $A(b)$. For a function $b \in (H^\infty)_1$, the weighted $L^2$-space is defined as
\begin{equation*}
L^2(b) := \left\{ f : \int_{\mathbb{D}} |f(z)|^2 (1-|b(z)|^2) \, dA(z) < \infty \right\},
\end{equation*}
and the bounded linear operator $S_b : L^2(b) \to L^2_a$ defined by
\begin{equation*}
S_b g := P\big((1-|b|^2) g\big),
\end{equation*}
where $P$ denotes the Bergman projection from $L^2(\mathbb{D})$ onto the Bergman space $L^2_a$.
Using (\ref{Int Bergman projection}), $S_bg$ has an integral formula of the form
\begin{equation*}
    S_bg(z)= \int_{\mathbb{D}} \frac{1 - |b(\omega)|^2}{(1 - z \overline{\omega})^2} g(\omega) \, dA(\omega).
\end{equation*}
 Now, for any $q \in L^2(b)$ and $g \in L^2_a$, we have
\begin{align*}
\langle S_b q, g \rangle_{L^2_a} = \langle P((1-|b|^2)q), g \rangle_{L^2_a} 
&= \langle (1-|b|^2)q, g \rangle_{L^2(\mathbb{D})} \\
&= \int_{\mathbb{D}} q(z) \overline{g(z)} (1-|b(z)|^2) \, dA(z) \\
&= \langle q, g \rangle_{L^2(b)}.
\end{align*}%
Thus, $S_b^* g = g$ for all $g \in L^2_a$, showing that $S_b^*$ acts as the inclusion of $L^2_a$ inside $L^2(b)$. In \cite[Proposition 3.5]{MR1406688}, Zhu gave an integral representation for functions in $A(\overline{b})$. He proved that every $f \in A(\overline{b})$ can be written as
\[
f(z) = \int_{\D} \frac{1 - |b(\omega)|^2}{(1 - z \overline{\omega})^2} g(\omega) \, dA(\omega),
\]
where $g$ is a uniquely determined holomorphic function satisfying
\[
\int_{\D} |g(z)|^2 (1 - |b(z)|^2) \, dA(z) < \infty.
\]

In \cite{MR3834828}, Chu demonstrated that $A(\overline{b})$ coincides with the range of the operator $S_b$. Combining (\ref{Int Bergman projection}) with the definition of $S_b$ yields an integral representation for the functions in $A(\overline{b})$. The following theorem, due to Chu, shows that the holomorphicity requirement on $g$ can be relaxed. However, a consequence of removing this constraint is the loss of uniqueness for the function $g$. For the sake of completeness, we include its proof.


\begin{theorem}\label{prop:integral-rep}
Let $b \in (H^\infty)_1$. A function $f$ belongs to $A(b)$ if and only if it admits an integral representation of the form
\begin{equation*}\label{eq:integral-rep-formula}
f(z) = \int_{\mathbb{D}} \frac{1 - |b(\omega)|^2}{(1 - z \overline{\omega})^2} g(\omega) \, dA(\omega), \quad z \in \mathbb{D},
\end{equation*}
for some function $g \in L^2(b)$.
\end{theorem}

\begin{proof}
    For $f, g \in L^2_a$, a direct computation using the definition of $S_b^*$ yields
\begin{align*}
\langle S_b S_b^* f, g \rangle_{L^2_a} 
= \langle T_{1-|b|^2} f, g \rangle_{L^2_a}.
\end{align*}
We have the operator identity 
\[
S_b S_b^* = I - T_b^* T_b.
\]

By Douglas' Theorem \cite[I-5]{MR1289670}, the set equality $A(\overline{b}) = S_b(L^2(b))$ is obtained. 

Consequently, every $f \in A(\overline{b})$ admits the integral representation
\[
f(z) = (S_b g)(z) = \int_{\mathbb{D}} \frac{1 - |b(\omega)|^2}{(1 - z \overline{\omega})^2} g(\omega) \, dA(\omega)
\]
for some function $g \in L^2(b)$. The proof is completed by noting that $A(b)$ and $A(\overline{b})$ are norm equivalent (see Proposition \ref{thm:norm-equiv}).
\end{proof}

\normalfont

The integral representation provided by the preceding theorem serves as a  tool to analyze the function-theoretic behavior of $A(b)$. To illustrate its utility, we observe several immediate applications. 

\begin{proposition}
Let $b_1$ and $b_2$ be elements of $(H^{\infty})_1$. Then $A(b_1)=A(b_2)$ if and only if there exist constants $c_1, c_2 > 0$ such that
\[
c_1 \leq \frac{1 - |b_1(z)|^2}{1 - |b_2(z)|^2} \leq c_2, \quad \text{for all } z \in \mathbb{D}.
\]
\end{proposition}

\begin{proof}
Suppose that
\[
c_1 \leq \frac{1 - |b_1(z)|^2}{1 - |b_2(z)|^2} \leq c_2, \quad z \in \mathbb{D}.
\]
Let $f \in A(b_1)$. By Theorem~\ref{prop:integral-rep}, there exists a measurable function $g$ such that
\[
\int_{\mathbb{D}} |g(z)|^2 (1 - |b_1(z)|^2)\, dA(z) < \infty
\]
and
\begin{align*}
f(z)
&= \int_{\mathbb{D}} \frac{1 - |b_1(\omega)|^2}{(1 - z \overline{\omega})^2} g(\omega)\, dA(\omega) \\
&= \int_{\mathbb{D}} \frac{1 - |b_2(\omega)|^2}{(1 - z \overline{\omega})^2}
\left( \frac{1 - |b_1(\omega)|^2}{1 - |b_2(\omega)|^2} g(\omega) \right) dA(\omega) \\
&= \int_{\mathbb{D}} \frac{1 - |b_2(\omega)|^2}{(1 - z \overline{\omega})^2} \tilde{g}(\omega)\, dA(\omega),
\end{align*}
where
\[
\tilde{g}(\omega) = \frac{1 - |b_1(\omega)|^2}{1 - |b_2(\omega)|^2} g(\omega).
\]

Now,
\begin{align*}
\int_{\mathbb{D}} |\tilde{g}(z)|^2 (1 - |b_2(z)|^2)\, dA(z)
&= \int_{\mathbb{D}} |g(z)|^2 \frac{(1 - |b_1(z)|^2)^2}{1 - |b_2(z)|^2}\, dA(z) \\
&= \int_{\mathbb{D}} |g(z)|^2 (1 - |b_1(z)|^2)
\left( \frac{1 - |b_1(z)|^2}{1 - |b_2(z)|^2} \right) dA(z) \\
&\leq c_2 \int_{\mathbb{D}} |g(z)|^2 (1 - |b_1(z)|^2)\, dA(z) \\
&< \infty.
\end{align*}

Thus $\tilde{g}$ satisfies the required integrability condition, and again by Theorem~\ref{prop:integral-rep}, it follows that $f \in A(b_2)$. Hence $A(b_1) \subseteq A(b_2)$. By similar argument, we get $A(b_2) \subseteq A(b_1)$. Thus $A(b_1) = A(b_2)$.

Conversely, suppose that $A(b_1) = A(b_2)$. By \cite[Theorem II]{aronszajn1950theory}, there exist constants $c_1, c_2 > 0$ such that
\[
c_1 k^{b_2}(z,z) \leq k^{b_1}(z,z) \leq c_2 k^{b_2}(z,z), \quad z \in \mathbb{D}.
\]
Since $$k^b(z,z) = \frac{1 - |b(z)|^2}{(1 - |z|^2)^2},$$ it follows that
\[
c_1 \leq \frac{1 - |b_1(z)|^2}{1 - |b_2(z)|^2} \leq c_2, \quad z \in \mathbb{D}.
\]
\end{proof}

We give another application of the integral representation. We show that $A(b)$ is invariant under $R_\alpha$ for every $\alpha \in \mathbb{D}.$

\begin{proposition}\label{thm:Ralpha-inv}
For any $b \in (H^\infty)_1$ and $\alpha \in \D$, the space $A(b)$ is invariant under $R_\alpha$; consequently $R_\alpha$ is a bounded operator on $A(b)$ for every $\alpha \in \mathbb{D}.$
\end{proposition}

\begin{proof}
Let $\alpha \in \mathbb{D}$ and $f \in A(b)$.
By Theorem \ref{prop:integral-rep},  we have $$f(z)= \int_{\mathbb{D}}{\frac{1- |b(w)|^2}{(1-z\overline{w})^2}g(w)dA(w)}$$
where $g \in L^2(b).$

For $z \neq \alpha$, 
\begin{eqnarray*}
   R_{\alpha}f(z)&=& \frac{f(z)-f(\alpha)}{z-\alpha}\\
   &=& \int_{\mathbb{D}} \frac{1-|b(w)|^2}{z-\alpha}g(w) \left(\frac{1}{(1-z \overline{w})^2} - \frac{1}{(1- \alpha \overline{w})^2} \right) dA(\omega)\\
   &=& \int_{\D} \frac{1 - |b(\omega)|^2}{(1 - z \overline{\omega})^2} 
                 \left( \overline{\omega}  \frac{(2 - \alpha \overline{\omega})}{(1 - \alpha \overline{\omega})^2} g(\omega) \right) dA(\omega) \\
                 &&\quad - z \int_{\D} \frac{1 - |b(\omega)|^2}{(1 - z \overline{\omega})^2} 
                 {\overline{\omega}}^2  \frac{g(\omega)}{(1 - \alpha \overline{\omega})^2} dA(\omega).
\end{eqnarray*}



Set
\[
g_1(\omega) = \overline{\omega} \cdot \frac{(2 - \alpha \overline{\omega})}{(1 - \alpha \overline{\omega})^2} g(\omega),
\]
\[
g_2(\omega) = \overline{\omega}^2 \cdot \frac{1}{(1 - \alpha \overline{\omega})^2} g(\omega).
\]

Since \(|1 - \alpha \overline{\omega}| \geq 1 - |\alpha|\) for all \(\omega \in \D\), so \(g_1, g_2 \in L^2(b)\).

Thus, for $z \neq \alpha$, we have
\begin{eqnarray*}   
(R_\alpha f)(z) &=& (S_bg_1)(z) - z (S_bg_2)(z)\\
&=& (S_bg_1)(z) - (M_z (S_bg_2))(z).
   \end{eqnarray*}  
Since $R_\alpha f$ is a holomorphic function and $S_bg_1 - M_z (S_bg_2) \in A(b)$, so $R_\alpha f \in A(b)$. Hence $R_{\alpha}(A(b))\subseteq A(b)$. 
As $A(b)$ is invariant under $R_\alpha$, it follows from the closed graph theorem that $R_\alpha$ is a bounded operator on $A(b)$.
This completes the proof.

\end{proof}


Zhu showed that every bounded holomorphic function on $\mathbb{D}$ belongs to sub-Bergman spaces. A natural question is whether the reproducing kernel functions of $L^2_a$ also belong to $A(b)$. The following proposition provides an affirmative answer to this question.

\begin{proposition}\label{Containment of bergman kernel}
    Let $b$ be in $(H^\infty)_{1}$. Then the reproducing kernel functions $k_\omega$ of $L^2_a$ belong to $A(b)$ for every $\omega\in \mathbb{D}$. 
\end{proposition}

\begin{proof}
Let $k_\omega$ and $k_\omega^b$ denote the reproducing kernel functions of $L^2_a$ and $A(b)$ respectively. These kernels satisfy the algebraic relation
$$
k_\omega^b(z) = (1 - \overline{b(\omega)}b(z)) k_\omega(z), \quad z \in \mathbb{D}.
$$
For any fixed $\omega \in \mathbb{D}$, we obtain the lower bound
$$
|1 - \overline{b(\omega)}b(z)| \geq 1 - |\overline{b(\omega)}||b(z)| \geq 1 - |b(\omega)| , \quad z \in \mathbb{D}.
$$
As $b$ is non-constant, this inequality ensures that the function defined by
$$
\phi(z) := \frac{1}{1 - \overline{b(\omega)}b(z)}
$$
belongs to $H^\infty$. Since $k_\omega^b \in A(b)$, by  \cite[Theorem 3.12]{MR1406688}, it follows that
$$
k_\omega = \phi k_\omega^b \in A(b).
$$


\end{proof}

The following theorem  establishes that the linear span of the reproducing kernel functions of the Bergman space $L^2_a$ is dense in $A(b)$.

\begin{theorem}\label{density of bergman kernel}
    The linear span of $\{k_{\omega}:\omega \in \mathbb{D}\}$ is dense in $A(b)$ for any function $b$ in $(H^\infty)_1$.
\end{theorem}

\begin{proof}
Let $M := {\operatorname{span} }\{k_{\omega} : \omega \in \mathbb{D}\}$. We have already shown that $k_\omega \in A(b)$ for all $\omega \in \mathbb{D}$. Therefore, $M$ is a subspace of $A(b)$. We claim that $M$ is dense in $A(b)$. For any $\omega \in \mathbb{D}$, we have
$$k_\omega(z) = \sum_{m=0}^\infty (m+1) \overline{\omega}^{m} z^{m}, \quad  z \in \mathbb{D}.$$
In \cite{MR3834828}, Chu showed that polynomials are dense in $A(b)$.
So, it is sufficient to show that every monomial $z^n$ for $n \geq 0$ is in $M$. Fix $n \geq 0$ and choose $N \in \mathbb{N}$ such that $N > n$. Let
$$\xi_j = e^{\frac{2\pi ij}{N}}, \quad j = 0,1,2,\dots,N-1$$
be the $N^{th}$ roots of unity.  We know that
$$\frac{1}{N} \sum_{j=0}^{N-1} \xi_j^k = 
\begin{cases} 
1, & \text{if } k \text{ is a multiple of } N \\ 
0, & \text{otherwise}.
\end{cases}$$

For $r \in (0,1)$, 
$$f_{n,r}(z) := \frac{1}{(n+1)r^nN} \sum_{j=0}^{N-1} \xi_j^n k_{r \xi_j}(z).$$

Clearly, $$f_{n,r} \in M  \quad \text{for every } r \in (0,1).$$
$k_{r \xi_j}$ is given by the power series 
$$k_{r \xi_j}(z) = \sum_{m=0}^{\infty} (m+1)(r \overline{\xi_j})^m z^m= \sum_{m=0}^{\infty} (m+1) r^m \xi_j^{-m} z^m.$$

From the above, we have the following:  
\begin{align*}
f_{n,r}(z)
&= \frac{1}{(n+1)r^nN}
   \sum_{j=0}^{N-1} \xi_j^n
   \sum_{m=0}^{\infty} (m+1)r^m\xi_j^{-m}z^m
   \nonumber\\
&= \sum_{m=0}^{\infty}
   \frac{m+1}{n+1}r^{m-n}
   \frac{1}{N}
   \sum_{j=0}^{N-1}\xi_j^{\,n-m}z^m.
\end{align*}

The inner sum vanishes unless $n-m$ is an integer multiple of $N$. If $n-m$ is a multiple of $N$, we have $n-m= tN$, where $t \in \mathbb{Z}$. As, $m \geq 0$, we have $t \leq 0$.
So, the inner sum does not vanish for $$m= n + lN ,\quad l=0,1 \ldots .$$

Now, we have $$f_{n,r}(z)= z^n + \sum_{l=1}^\infty \frac{n+lN+1}{n+1}r^{lN}z^{n+lN},$$
which provides the following inequality

$$|f_{n,r}(z)- z^n| \leq \sum_{l=1}^\infty \frac{n+lN+1}{n+1}r^{lN}.$$
As the summation on the right hand side is independent of $z$, we have
\begin{equation}\label{e1}
    \|f_{n,r}(z)- z^n\|_{\infty} \leq \sum_{l=1}^\infty \frac{n+lN+1}{n+1}r^{lN}.
    \end{equation}

Set $s= r^N$. Therefore, 
\begin{align*}
\sum_{l=1}^{\infty}
\frac{n+lN+1}{n+1}r^{lN}
&= \sum_{l=1}^{\infty}
\left(1+\frac{lN}{n+1}\right)s^l
\nonumber\\
&= \sum_{l=1}^{\infty}s^l
   +\frac{N}{n+1}\sum_{l=1}^{\infty}ls^l
\nonumber\\
&= \frac{s}{1-s}
   +\frac{N}{n+1}\frac{s}{(1-s)^2}.
\end{align*}

As $r \longrightarrow 0$, we get $$\sum_{l=1}^ \infty \frac{n + lN +1}{n+1}r^{lN} \longrightarrow 0.$$ This will imply $$\lVert f_{n,r}-z^n \rVert_{\infty} \longrightarrow 0.$$

From \eqref{e1}, it follows that $f_{n,r}-z^n \in H^\infty$, and hence is a multiplier of $A(b).$

So, 
$$\lVert f_{n,r}- z^n \rVert _{A(b)}= \lVert (f_{n,r} - z^n)1 \rVert_{A(b)} \leq \lVert f_{n,r} - z^n\rVert_{\infty} \lVert 1\rVert _{A(b)}.$$

As, $ r \longrightarrow 0, f_{n,r} \longrightarrow z^n$ in $A(b)$ norm. This shows that $M$ is dense in $A(b)$. This completes the proof.

\end{proof}

\section{The operator $Y_b$}
\label{Yb operator}
In this section, we study the operator $Y_b$ on the sub-Bergman space $A(b)$. Recall that the operator $Y_b$ is defined as 
$$Y_b:= M_z \arrowvert A(b) : A(b) \to A(b).$$
The following theorem  shows that $Y_b^* $ belongs to the Cowen-Douglas class $B_1(\mathbb{D})$.

\begin{theorem}\label{thm:CD-property}
For any non- constant holomorphic function $b$ in $(H^\infty)_1$, the operator $Y_b^*$ belongs to the Cowen--Douglas class $B_1(\D)$.
\end{theorem}

\begin{proof}

Let $\omega \in \mathbb{D}.$ As $Y_b$ is a multiplication operator, $\ker(Y_b- \omega I)=\{0\}$. 
We claim that $$\text{ran}(Y_b-\omega I)=(\mathbb{C}k_{\omega}^b)^\perp. $$

Let $ f \in \text{ran}(Y_b-\omega I) $. There is a $ g \in A(b)$ such that $$f=(Y_b-\omega I)g. $$

This implies $f=(z-\omega)g$. Clearly, $f(\omega)=0$. So, by reproducing property, $\langle f, k_{\omega}^b \rangle=f(\omega)=0$. Hence $f \in (\mathbb{C}k_{\omega}^b)^\perp$. 

Conversely, let $f \in (\mathbb{C}k_{\omega}^b)^\perp$. So, by the reproducing property, $f(\omega)=0$.

Now, $$R_\omega f(z)= \frac{f(z)}{z-\omega} \quad \mbox{for} \quad z \neq \omega. $$
This implies that $$f(z)=(z-\omega)(R_\omega f)(z).$$
By Proposition \ref{thm:Ralpha-inv}, $A(b)$ is invariant under $R_\omega$ for all  $\omega \in \mathbb{D}$. So, $f=(Y_b- \omega I)R_\omega f$ is an element of $\text{ran}(Y_b- \omega I)$.

Hence $$\text{ran}(Y_b-\omega I)=(\mathbb{C}k_{\omega}^b)^\perp \text{ and } \ker(Y_b^*-\overline{\omega}I)=\mathbb{C}k_{\omega}^b.$$
 
Since $\text{ran}(Y_b- \omega I)$ is closed, it follows that $$\text{ran}(Y_b^*-\overline{\omega}I)=\ker(Y_b- \omega I)^\perp = A(b).$$ The linear span of reproducing kernel functions in a reproducing kernel Hilbert space is dense. So, 
$$\overline{\text{span}}\{\ker (Y^*_b - \overline{\omega} I):\omega \in \mathbb{D} \} = A(b).$$

Consequently, the operator  $Y_b^*$ belongs to $ \in B_1(\mathbb{D})$ for every $b\in (H^\infty) _{1}.$

\end{proof}

Since for every $\omega \in \mathbb{D}$, $\ker(Y_b^* - \omega I) = \C k_{\bar{\omega}}^b$. Thus a natural holomorphic section for the operator $Y_b^*$ is $$\gamma_{Y_b^*}(\omega) = k_{\bar{\omega}}^b, \quad \omega\in \mathbb{D}.$$


In the following lemma, we calculate the curvature of the line bundle associated with $Y_b^*$ using the formula (\ref{curvature formula}). 

\begin{proposition}\label{thm:curvature}
For any  $b \in (H^\infty)_1$, the curvature of $Y_b^*$ is given by
\[
\mathcal{K}_{Y_b^*}(\omega) = \left( \frac{2}{(1 - |\omega|^2)^2} -\frac{|b'(\bar{\omega})|^2}{(1 - |b(\bar{\omega})|^2)^2} \right)\, d\overline{\omega}\wedge d\omega, \quad  \omega \in \mathbb{D}.
\]
\end{proposition}

\begin{proof}
It is easy to check that
\[
\|k_{\bar{\omega}}^b\|^2 = \frac{1 - |b(\bar{\omega})|^2}{(1 - |\omega|^2)^2}.
\]
Taking logarithms, we get
\[
\log \|k_{\bar{\omega}}^b\|^2 = \log(1 - |b(\bar{\omega})|^2) - 2\log(1 - |\omega|^2).
\]
Consequently,
\begin{eqnarray}\label{Curv 1}
  \frac{\partial}{\partial\bar{\omega}}\log\|k_{\bar{\omega}}^b\|^2 
&=& \frac{-1}{1 - |b(\bar{\omega})|^2}\cdot\frac{\partial}{\partial\bar{\omega}}\big(b(\bar{\omega})\overline{b(\bar{\omega})}\big) - \frac{2}{1 - |\omega|^2}\cdot\frac{\partial}{\partial\bar{\omega}}(1 - |\omega|^2) \nonumber\\ 
&=& -\frac{b'(\bar{\omega})\overline{b(\bar{\omega})}}{1 - |b(\bar{\omega})|^2} + \frac{2\omega}{1 - |\omega|^2}.
\end{eqnarray}

From (\ref{Curv 1}), we get

\begin{eqnarray*}\label{curv 9}
    \frac{\partial^2}{\partial\omega\partial\bar{\omega}}\log\|k_{\bar{\omega}}^b\|^2
&=& \frac{\partial}{\partial\omega}\!\left[-\frac{b'(\bar{\omega})\overline{b(\bar{\omega})}}{1 - |b(\bar{\omega})|^2} + \frac{2\omega}{1 - |\omega|^2}\right]\\
&=& \frac{2}{(1 - |\omega|^2)^2} -\frac{|b'(\bar{\omega})|^2}{(1 - |b(\bar{\omega})|^2)^2}
\end{eqnarray*}

Hence, 
\begin{eqnarray*}    
\mathcal{K}_{Y_b^*}(\omega) &=&\frac{\partial^2}{\partial\omega\partial\bar{\omega}}\log\|k_{\bar{\omega}}^b\|^2\, d\overline{\omega}\wedge d\omega\\
&=& \left(\frac{2}{(1 - |\omega|^2)^2} -\frac{|b'(\bar{\omega})|^2}{(1 - |b(\bar{\omega})|^2)^2}\right)\,d\overline{\omega}\wedge d\omega.
\end{eqnarray*}
\end{proof}

Since the curvature of the line bundle is a complete invariant for the operators in $B_1(\mathbb{D})$, in the following theorem, we provide a necessary and sufficient condition for unitary equivalence of $Y_{b_{1}}^*$  and $Y_{b_2}^*$ using the preceding proposition.

\begin{theorem} \label{thm: unit eq}
Let $b_1, b_2$ be functions in $(H^\infty)_1$. Then $Y_{b_1}^*$ and $Y_{b_2}^*$ are unitarily equivalent if and only if
\[
\frac{|b_1'(\omega)|}{1 - |b_1(\omega)|^2} = \frac{|b_2'(\omega)|}{1 - |b_2(\omega)|^2} \quad \text{for every } \omega \in \mathbb{D}.
\]
\end{theorem}

\begin{proof}
By Theorem \ref{thm:CD-property}, $Y_{b_1}^*, Y_{b_2}^* \in B_1(\D)$. They are unitarily equivalent if and only if their curvatures coincide. From Proposition \ref{thm:curvature}, this occurs precisely when
\[
\frac{|b_1'(\bar{\omega})|^2}{(1 - |b_1(\bar{\omega})|^2)^2} = \frac{|b_2'(\bar{\omega})|^2}{(1 - |b_2(\bar{\omega})|^2)^2} \quad \text{for every } \omega \in \mathbb{D}.
\]
Replacing $\omega$ by $\bar{\omega}$ and taking square roots, we get
$$
\frac{|b_1'(\omega)|}{1 - |b_1(\omega)|^2} = \frac{|b_2'(\omega)|}{1 - |b_2(\omega)|^2} \quad \text{for every } \omega \in \mathbb{D}.
$$
\end{proof}
We give several applications of the above theorem.

\begin{corollary}\label{Family of CD Operators}
    Let $\mathcal{B}:=\{b_{\alpha,n}(z)=\alpha z^n: 0 <|\alpha| \leq 1, n \in \mathbb{N}\}$. Then the operators $Y_{b_{\alpha,n}}$ and $Y_{b_{\alpha',m}}$ are unitarily equivalent if and only if $$n= m \hspace{.3cm}\mbox{and}\hspace{.3cm} |\alpha|=|\alpha'|.$$
\end{corollary}

\begin{proof}
It is easy to see that if $n=m$ and $|\alpha|=|\alpha'|$, by Theorem \ref{thm: unit eq}, $Y_{b_{\alpha,n}}$ and $Y_{b_{\alpha',m}}$ are unitarily equivalent.

Assume $Y_{b_{\alpha,n}}$ and $Y_{b_{\alpha',m}}$ are unitarily equivalent. 
 By Theorem \ref{thm: unit eq},
 \begin{equation}\label{Cal 1}
     \frac{n |\alpha| |\omega|^{n-1}}{1- |\omega|^{2n}}=\frac{m |\alpha'| |\omega|^{m-1}}{1- |\omega|^{2m}} \quad \text{ for every } \omega\in \mathbb{D}.
 \end{equation}
 
Without loss of generality, we assume that $n \geq m.$ 
For $\omega \neq 0,$
$$\frac{n|\alpha||\omega|^{n-m}}{1-|\omega|^{2n}}= \frac{m|\alpha'|}{1-|\omega|^{2m}}$$
which implies
\begin{equation}\label{Cal 2}
    \frac{n|\alpha|}{m|\alpha'|}= \frac{1-|\omega|^{2n}}{(1-|\omega|^{2m})(|\omega|^{n-m})}.
\end{equation}

As (\ref{Cal 2}) is true for every $\omega \neq0 $, this forces $n=m$. From (\ref{Cal 1}) we get $|\alpha|=|\alpha'|$.
This completes the proof.
 
\end{proof}
Let $\text{Aut}(\mathbb{D})$ denote the set of all biholomorphic maps defined on the unit disk $\mathbb{D}$.
\begin{corollary}
    Let $b_1, b_2 \in \text{Aut}(\mathbb{D})$. The operators $Y_{b_1}$ and $Y_{b_2}$ are unitarily equivalent. 
\end{corollary}

\begin{proof}
    For any $b \in \text{Aut}(\mathbb{D})$, the equality 
     $$\frac{|b'(\omega)|}{1-|b(\omega)|^2}=\frac{1}{1-|\omega|^2}$$ holds for every $\omega \in \mathbb{D}.$ 
     So, by Theorem \ref{thm: unit eq},  $Y_{b_1}$ and $ Y_{b_2}$ are unitarily equivalent.
\end{proof}

\begin{corollary}
    Let $b \in \text{Aut}(\mathbb{D})$ and $\tilde{b} \in (H^\infty)_1$ such that $Y_b$ and $ Y_{\tilde{b}}$ are unitarily equivalent. Then $\tilde{b}$ belongs to $ \text{Aut}(\mathbb{D}).$ 
\end{corollary}

\begin{proof}
    As $Y_b$ and $Y_{\tilde{b}}$ are unitarily equivalent, by Theorem \ref{thm: unit eq}, we have 
 $$\frac{|b'(\omega)|}{1-|b(\omega)|^2}= \frac{|\tilde{b}'(\omega)|}{1-|\tilde{b}(\omega)|^2}, \quad \omega\in \mathbb{D}. $$
 As $b \in \text{Aut}(\mathbb{D})$, $$\frac{|\tilde{b}'(\omega)|}{1-|\tilde{b}(\omega)|^2}=\frac{1}{1-|\omega|^2}, \quad \omega\in \mathbb{D}.$$

 Now, by Schwarz-Pick lemma \cite[Lemma 1.2]{MR2261424}, $\tilde{b} \in \text{Aut}(\mathbb{D}).$
\end{proof}

\begin{corollary}\label{auto-equi}
    Let $B_1$ and $B_2$ be two finite Blaschke products. The operators $Y_{B_1}$ and $Y_{B_2}$ are unitarily equivalent if and only if there is a $b \in \text{Aut}(\mathbb{D})$ such that $B_1=b \circ B_2.$
\end{corollary}

\begin{proof}
 By Theorem \ref{thm: unit eq} and \cite[Theorem 1.2]{MR4438572}, it follows that $Y_{B_1}$ and $Y_{B_2}$ are unitarily equivalent if and only if
 there exists  $b \in \text{Aut}(\mathbb{D})$ such that $B_1=b \circ B_2$. 
\end{proof}

\begin{corollary} 
   Let $B_1$ and $B_2$ be two finite Blaschke products. The operators $Y_{B_1}$ and $Y_{B_2}$ are unitarily equivalent if and only if the set of zeros of $B_1^{\prime}$ along with its multiplicities is the same as that of the set of zeros of $B_2^{\prime}$ along with its multiplicities. As a consequence, it follows that if degree of $B_1$ is not equal to degree of $B_2$, then $Y_{B_1}$ is not unitarily equivalent to $Y_{B_2}$.
\end{corollary}

\begin{proof}
We recall from \cite[p.~300, \S15.1.2, Remarks~(ii)]{MR601594} that  the finite Blaschke products are  proper holomorphic maps of $\mathbb{D}$ into $\mathbb{D}$. The result follows directly from \cite[Corollary 1]{MR1479037} and Corollary \ref{auto-equi}.
\end{proof}

\begin{corollary}
 Let $B_1$ and $B_2$ be two finite Blaschke products. Assume that there exists a point $\alpha$ in $\mathbb{D}$ such that $B_1(\alpha)=B_2(\alpha)=0$. Then $Y_{B_1}$ and $Y_{B_2}$ are unitarily equivalent if and only if $B_1(\omega)=e^{i\theta}B_2(\omega)$ for all $\omega \in \mathbb{D}$ and for some $\theta \in \mathbb{R}$.
\end{corollary}
\begin{proof}
   Let us assume that  $Y_{B_1}$ is  unitarily equivalent to $Y_{B_2}$. By Corollary \ref{auto-equi}, there exists a $b\in\text{Aut}(\mathbb{D})$ such that $B_1(\omega)=b(B_2(\omega))$ for all $\omega \in \mathbb{D}$. Since $B_1(\alpha)=B_2(\alpha)=0$, we have $b(0)=0$, and hence $b(z)=e^{i\theta}z$ for all $z\in \mathbb{D}$ and some $\theta\in \mathbb{R}$. Therefore, $B_1(\omega)=e^{i \theta}B_2(\omega)$ for all $\omega\in \mathbb{D}$. The converse follows from Theorem \ref {thm: unit eq}. 
\end{proof}
\subsection{Carath\'{e}odory Angular Derivatives}
In this subsection, we show that the unitary equivalence of $Y_{b_1}$ and $Y_{b_2}$ forces $b_1$ and $b_2$ to have the same set of Carathéodory angular derivative points on the unit circle $\mathbb{T}$. The notion of the Carath\'{e}odory angular derivative, a classic tool in geometric function theory, has emerged as a key ingredient in modern operator theory. For a function $b \in (H^\infty)_1$ and a point $\zeta \in \mathbb{T}$, $b$ possesses a Carath\'{e}odory angular derivative at $\zeta$ provided that $b$ and $b'$ have non-tangential limits at $\zeta$ and $|b(\zeta)| = 1$. We recall the following fundamental result from \cite[Theorem 4.8]{MR2986324}, which gives a necessary and sufficient condition for the existence of the Carathéodory angular derivative. A function $b \in (H^\infty)_1$ has a Carathéodory angular derivative at a point $\zeta \in \mathbb{T}$ if and only if 
\begin{equation}\label{Julia Car Thm} 
  c := \liminf_{z \to \zeta} \frac{1 - |b(z)|}{1 - |z|}=\liminf_{z \to \zeta} \frac{1 - |b(z)|^2}{1 - |z|^2} < \infty.
 \end{equation}


 
In the case, when the \emph{Carath\'{e}odory angular derivative} exists at $\zeta$, we have
\[
c = |b'(\zeta)| = \zeta~ \overline{b(\zeta)}~ b'(\zeta) > 0.
\]


We say that a point $\zeta \in \mathbb{T}$ is a Carath\'{e}odory angular derivative point of $b$ if the Carath\'{e}odory angular derivative of $b$ exists at $\zeta$. 

We introduce a class of functions that will be of interest in our study.

\begin{definition}
Let $A(\mathbb{D})$ denote the disk algebra, that is, the Banach algebra of all functions holomorphic on $\mathbb{D}$ and continuous on $\overline{\mathbb{D}}$. We define the subalgebra $\mathcal{SA}(\mathbb{D})$ of $A(\mathbb{D})$ by
\[
\mathcal{SA}(\mathbb{D})
:= \left\{ f \in A(\mathbb{D}) : f' \in A(\mathbb{D}) \right\}.
\]
\end{definition}

\begin{theorem}\label{thm:ADC}
Let \( b_{1}, b_{2} \in \mathcal{SA}(\mathbb{D}) \cap (H^\infty)_1 \). Assume that $Y_{b_1}$ and $Y_{b_2}$ are unitarily equivalent. Then \( b_{1} \) and \( b_{2} \)  have the same set of Carath\'{e}odory angular derivative points.
\end{theorem}

\begin{proof}
Since $Y_{b_1}$ and $ Y_{b_2}$ are unitarily equivalent, by Theorem \ref{thm: unit eq}, we have

\begin{equation}\label{Curvature equality}
\frac{|b_1'(\omega)|}{1 - |b_1(\omega)|^2} = \frac{|b_2'(\omega)|}{1 - |b_2(\omega)|^2} \quad \text{for every } \omega \in \mathbb{D}.
\end{equation}
Let \( \zeta \in \mathbb{T} \) be a point at which the function \(b_{1}\) has Carath\'{e}odory angular derivative. By (\ref{Julia Car Thm}), we have
$$ c = \liminf_{z \to \zeta} \frac{1 - |b_1(z)|^2}{1 - |z|^2} < \infty$$ and $c= |b_1'(\zeta)|$. There exists a sequence \( (\omega_{n}) \) in \( \mathbb{D} \) such that \( \omega_{n}\longrightarrow \zeta \) as \( n\longrightarrow \infty \), and
\[
\lim_{n\to \infty}\frac{1 - |b_1(\omega_n)|^2}{1 - |\omega_n|^2} = c = |b_1'(\zeta)| > 0.
\]

Since \( b_{1} \in \mathcal{SA}(\mathbb{D}) \), so \( b_{1}' \) is continuous on \( \overline{\mathbb{D}} \). Consequently,
\begin{equation}\label{limit}
   \frac{1 - |\omega_n|^2}{1 - |b_1(\omega_n)|^2} |b_1'(\omega_n)| \longrightarrow \frac{1}{c} |b_1'(\zeta)| = 1, \qquad \text{as } n \longrightarrow \infty.
 \end{equation}

From (\ref{Curvature equality}) and (\ref{limit}) we deduce that
\[
\frac{1 - |\omega_n|^2}{1 - |b_2(\omega_n)|^2} |b_2'(\omega_n)| \longrightarrow 1, \qquad \text{as } n \longrightarrow \infty.
\]

Fix  $\eta \in (0,1)$. For sufficiently large $n$, we have
\[
\eta \leq \frac{1 - |\omega_n|^2}{1 - |b_2(\omega_n)|^2} |b_2'(\omega_n)| \leq \frac{1 - |\omega_n|^2}{1 - |b_2(\omega_n)|^2} \|b_2'\|_\infty .
\]

Hence 
$$\liminf_{z \to \zeta} \frac{1 - |b_2(z)|^2}{1 - |z|^2} < \infty.$$

Therefore \( b_{2} \) has a Carath\'{e}odory angular derivative at \( \zeta \). By similar argument, it follows that if $b_2$ has  Carath\'{e}odory angular derivative at $\zeta$, then $b_1$ also has Carath\'{e}odory angular derivative at $\zeta$. 
Thus we conclude that \( b_{1} \) and \( b_{2} \) share exactly the same set of Carath\'{e}odory angular derivative points.
\end{proof}
\begin{remark}
We now investigate whether the converse of the above theorem holds true; as it turns out, the converse is false. Set $b_1(z)=z$ and $b_2(z)=z^2$. It is trivial to see that $b_1, b_2 \in \mathcal{SA}(\mathbb{D}) \cap (H^\infty)_1$ and Carath\'{e}odory angular derivative exist at every $\zeta \in \mathbb{T}.$ Direct verification shows that
\[
\frac{|b_1'(\omega)|}{1 - |b_1(\omega)|^2} \neq \frac{|b_2'(\omega)|}{1 - |b_2(\omega)|^2} \quad \text{for all } \omega \in \mathbb{D}.
\]
So, by Theorem \ref{thm: unit eq}, $Y_{b_1}$ and $Y_{b_2}$ are not unitarily equivalent.
\end{remark}

\section{The Operator $X_b$}
\label{Xb operator}
This section deals with the operator $X_b$ on the sub-Bergman space $A(b)$. Recall that the operator $X_b$ is defined as  $$X_b:= M_z^*\arrowvert_{A(b)} :A(b)\to A(b).$$ 

For any $f\in L^2_a$, we have the following integral representation
$$(M_z^*f)(z)= \langle M_z^*f, k_z \rangle_{L^2_a}= \langle f, M_zk_z \rangle_{L^2_a}= \int _{\mathbb{D}}\frac{f(\xi)\overline{\xi}}{(1-z\overline{\xi})^2} dA(\xi).$$

Since $X_b$ is the restriction of $M_z^*$ to $A(b)$, it follows immediately that, for any $f \in A(b)$,
\begin{equation}\label{int rep X_b(1)}
    (X_bf)(z)=\int _{\mathbb{D}}\frac{f(\xi)\overline{\xi}}{(1-z\overline{\xi})^2} dA(\xi).
\end{equation}

The following theorem gives a description of the action of the operator $X_b$ using the integral representation of functions in the space $A(b)$.


 \begin{theorem}\label{Int Rep X_bf Theorem}
Let \( f \in A(b) \) such that
\[
f(z) = \int_{\D} \frac{ 1 - |b(\omega)|^2}{(1 - z\bar{\omega})^2}g(\omega) \, dA(\omega).
\] for some $g \in L^2(b)$,
 then the operator \( X_b \) acts on \( f \) as
\[
(X_b f)(z) = \int_{\D} \frac{1 - |b(\omega)|^2}{(1 - z\bar{\omega})^2} \, \tilde{g}(\omega) \, dA(\omega),
\]
where \( \tilde{g}(\omega) = \bar{\omega} g(\omega) \).
\end{theorem}

\begin{proof}
 From the integral representation of $X_b$ given in (\ref{int rep X_b(1)}), it follows that
\[
(X_b f)(z) = \int_{\D} \int_{\D}\frac{g(\omega) (1 - |b(\omega)|^2)}{(1 - \xi \bar{\omega})^2} \frac{\overline{\xi}}{(1 - z \overline{\xi})^2} \, dA(\omega) \, dA(\xi).
\]

Set $$I= \int_{\D} \int_{\D}\frac{|g(\omega)| (1 - |b(\omega)|^2)}{|1 - \xi \bar{\omega}|^2} \frac{|\overline{\xi}|}{|1 - z \overline{\xi}|^2} \, dA(\omega) \, dA(\xi).$$

It is easy to observe that $$\sup\limits_{\xi \in \mathbb{D}} \frac{|\overline{\xi}|}{|1-z \overline{\xi}|^2} \leq\frac{1}{(1-|z|)^2}.$$

So, \begin{eqnarray*}
I &\leq& \frac{1}{(1- |z|)^2} \int_{\D} \int_{\D}\frac{|g(\omega)| (1 - |b(\omega)|^2)}{|1 - \xi \bar{\omega}|^2} dA(\omega) dA(\xi)\\
&=& \frac{1}{(1- |z|)^2} \int _{\mathbb{D}}|g(\omega)|(1-|b(\omega)|^2) \int _{\mathbb{D}} \frac{1}{|1-\xi \overline{\omega}|^2} dA(\xi) dA(\omega).
\end{eqnarray*}
By \cite[Lemma 2]{MR1990528},
$$\int_\mathbb{D}\frac{1}{|1-\xi \overline{\omega}|^2}dA(\xi) \in L^2(\mathbb{D}).$$
Also, $g \in L^2(b)$. So, by the Cauchy-Schwarz inequality,
$$\int _{\mathbb{D}}|g(\omega)|(1-|b(\omega)|^2) \int _{\mathbb{D}} \frac{1}{|1-\xi \overline{\omega}|^2} dA(\xi) dA(\omega)  < \infty.$$ 

By the Fubni's theorem, we get
\begin{align*}
(X_b f)(z)
&= \int_{\D} g(\omega) (1 - |b(\omega)|^2) \left\{ \int_{\D} \frac{\overline{\xi}}{(1 - \xi \bar{\omega})^2 (1 - z \overline{\xi})^2} \, dA(\xi) \right\} dA(\omega) \\
&= \int_{\D} g(\omega) (1 - |b(\omega)|^2) \langle k_{\omega}, M_z k_z \rangle_{L^2_a} \, dA(\omega) \\
&= \int_{\D} g(\omega) (1 - |b(\omega)|^2) \langle \bar{\omega} k_{\omega}, k_z \rangle_{L^2_a} \, dA(\omega) \\
&= \int_{\D} \bar{\omega} g(\omega) (1 - |b(\omega)|^2) \langle k_{\omega}, k_z \rangle_{L^2_a} \, dA(\omega) \\
&= \int_{\D} \bar{\omega} g(\omega) (1 - |b(\omega)|^2) k(z, \omega) \, dA(\omega) \\
&= \int_{\D} \frac{1 - |b(\omega)|^2}{(1 - z\bar{\omega})^2} \, \tilde{g}(\omega) \, dA(\omega).
\end{align*}
This completes the proof.
\end{proof}

\begin{remark}
 For any $f \in A(b)$, the integral representation for $X_bf$ given in the previous theorem is valid even if we replace $X_b$ with $M_z^*$. So, on replacing $X_b$ with $M_z^*$, Theorem \ref{Int Rep X_bf Theorem} along with Theorem \ref{prop:integral-rep} gives an alternative proof that $M_z^*f \in A(b)$ when $f \in A(b)$, that is,
 $A(b)$ is invariant under $M_z^*$.
\end{remark}
We now verify the properties required for $X_b$ to belong to the Cowen-Douglas class $B_1(\mathbb{D})$. We begin with the following lemma, which describes the point spectrum of $X_b$.

\begin{lemma} \label{X_b point spect}
    The point spectrum of $X_b$ is $\sigma_p(X_b)=\mathbb{D}$, and $\ker (X_b-\omega I)=\mathbb{C}k_{\overline{\omega}} \text{  for every } \omega \in \mathbb{D}$. 
\end{lemma}

\begin{proof} By a direct computation, it follows that
\[ 
M_z^* k_{\bar{\omega}} = \omega k_{\bar{\omega}} \quad \text{for every } \omega \in \mathbb{D}.
\] 
By Theorem~\ref{Containment of bergman kernel}, $k_{\omega} \in A(b)$ for all $\omega \in \mathbb{D}$. Since $X_b$ is the restriction of $M_z^*$ to $A(b)$, it follows that
\begin{equation}\label{Point spectrum of X_b}
    X_b k_{\bar{\omega}} = \omega k_{\bar{\omega}} \quad \text{for every } \omega \in \mathbb{D}.
\end{equation}
Equation \eqref{Point spectrum of X_b} immediately yields the inclusion $\mathbb{D} \subseteq \sigma_p(X_b)$. As $X_b$ is a restriction of $M_z^*$,
\[
\sigma_p(X_b) \subseteq \sigma_p(M_z^*) = \mathbb{D}.
\]
Consequently, we obtain $\sigma_p(X_b) = \mathbb{D}$. 

Clearly,  $\dim \ker(X_b - \omega I) \geq 1$ for all $\omega \in \mathbb{D}$. Since $\ker(X_b - \omega I) \subseteq \ker(M_z^* - \omega I)$, this would imply $\dim \ker(X_b - \omega I) \leq \dim \ker(M_z^* - \omega I)= 1$. Hence $\dim \ker(X_b - \omega I) =1$. We therefore conclude that 
\[
\ker(X_b - \omega I) = \mathbb{C}k_{\overline{\omega}} \quad \text{for  } \omega \in \mathbb{D}.
\]
\end{proof}
Now we prove the surjectivity of $X_b-\lambda I$ for every $\lambda\in\mathbb{D}$, which is a crucial ingredient to establish that $X_b$ belongs to the Cowen–Douglas class $B_1(\mathbb{D})$. The proof relies on the following lemma.
\begin{lemma}\label{Lemma: Polynomial Bound}
    For any $a \in \mathbb{D}$ and polynomial $p$, we have
    $$\lVert p\rVert_{L^2(b)}^2 \leq C_a \lVert (z-a)p \rVert_{L^2(b)}^2$$
\end{lemma}

\begin{proof}
    Let $D(a,R):=\{z: |z-a|<R\}$. Let $R > r > 0$ such that $\overline{D(a, R)} \subseteq \mathbb{D}$. Consider the annulus $$A_{r,R}(a) := \{ z \in \mathbb{D} : r < |z-a| < R \}.$$ As $b$ is non-constant, $|b(z)| < 1$ on $\mathbb{D}$ by the maximum modulus principle. Thus, there exists $\delta > 0$ such that
\begin{equation}\label{p1}
    1 - |b(z)|^2 \geq \delta, \quad z \in \overline{A_{r,R}(a)}.
\end{equation}

We prove that there is a constant $C_{a,r,R} > 0$ such that
\begin{equation}\label{4.3 claim 1}
    \int _{D(a,r)} |p(z)|^2 \, dA(z) \leq C_{a,r,R} \int_{A_{r,R}(a)} |p(z)|^2 \, dA(z),
\end{equation}
 for every polynomial $p$.
 
Expanding $p(z)$ around $a$, we have
$$p(z) = \sum_{n=0}^N c_n (z-a)^n.$$

It is easy to observe that
\begin{equation}\label{4.3,20}
   \int _{D(a,r)}|p(z)|^2 dA(z) = \sum_{n=0}^N |c_n|^2 \frac{r^{2n+2}}{n+1}. 
\end{equation}

Similarly,
\begin{equation}\label{4.3, 21}
    \int _{A_{r,R}(a)}|p(z)|^2 dA(z)= \sum_{n=0}^N |c_n|^2 \frac{R^{2n+2}-r^{2n+2}}{n+1}.
\end{equation}

For $n \geq 0$, the inequality $$\left( \frac{R}{r} \right)^{2n+2} - 1 \geq \left( \frac{R}{r} \right)^2 - 1$$ holds. 

We  therefore get
\begin{align*}
R^{2n+2} - r^{2n+2} &= r^{2n+2} \left( \left( \frac{R}{r} \right)^{2n+2} - 1 \right) \\
&\geq r^{2n+2} \left( \left( \frac{R}{r} \right)^{2} - 1 \right).
\end{align*}

Rearranging this inequality yields the upper bound for $r^{2n+2}$, namely,

$$r^{2n+2} \leq \frac{1}{\left( \frac{R}{r} \right)^{2} - 1} \left( R^{2n+2}- r^{2n+2} \right).$$

Using (\ref{4.3,20}) and (\ref{4.3, 21}), we have
\begin{equation}\label{4.3, 22}
    \int _{D(a,r)}|p(z)|^2 \, dA(z) \leq \frac{1}{\left( \frac{R}{r} \right)^{2} - 1} \int _{A_{r,R}(a)} |p(z)|^2 dA(z).
\end{equation}

Here, $$C_{a,r,R}= \frac{1}{(\frac{R}{r})^2-1}.$$

This completes the proof of the claim in (\ref{4.3 claim 1}).
\newline

For any polynomial $p$,

$$\int_{D(a,r)}|p(z)|^2(1- |b(z)|^2)dA(z) \leq \int_{D(a,r)}|p(z)|^2 dA(z). $$
Using (\ref{4.3, 22}), we have
$$\int_{D(a,r)}|p(z)|^2(1- |b(z)|^2)dA(z)\leq C_{a,r,R} \int _{A_{r,R}(a)}|p(z)|^2 dA(z).$$

By \eqref{p1}, we get
$$\int _{A_{r,R}(a)} |p(z)|^2 dA(z) \leq \frac{1}{\delta}\int _{A_{r,R}(a)}|p(z)|^2 (1- |b(z)|^2)dA(z).$$

Consequently, it follows that 
\begin{equation}\label{4.3 , 23}
    \int_{D(a,r)}|p(z)|^2(1-|b(z)|^2)dA(z) \leq \frac{C_{a,r,R}}{\delta} \int _{A_{r,R}(a)} |p(z)|^2 (1-|b(z)|^2)dA(z).
\end{equation}

Since $|z-a| \geq r$ on $A_{r,R}(a)$, 
\begin{equation}\label{4.3, 24}
    |p(z)|^2 \leq \frac{1}{r^2}|z-a|^2 |p(z)|^2, \quad z\in A_{r,R}(a).
\end{equation}


Using (\ref{4.3, 24}),
\begin{equation}\label{4.3, 25}
 \int_{A_{r,R}(a)}|p(z)|^2(1- |b(z)|^2)dA(z) \leq \frac{1}{r^2} \int _{A_{r,R}(a)}|z-a|^2|p(z)|^2(1-|b(z)|^2)dA(z).   
\end{equation}


Again by using (\ref{4.3 , 23}) and (\ref{4.3, 25}), we have
\begin{equation}
    \int _{D(a,r)}|p(z)|^2(1-|b(z)|^2)dA(z) \leq \frac{C_{a,r,R}}{\delta r^2} \int_{A_{r,R}(a)}|z-a|^2|p(z)|^2(1-|b(z)|^2) dA(z).
\end{equation}

This will imply that
\begin{equation}\label{4.3, 27}
    \int _{D(a,r)}|p(z)|^2(1-|b(z)|^2)dA(z) \leq \frac{C_{a,r,R}}{\delta r^2} \int_{\mathbb{D}}|z-a|^2|p(z)|^2(1-|b(z)|^2) dA(z).
\end{equation}

On $\mathbb{D} \setminus D(a,r)$, we have $|z-a| \geq r$, so,
$$|p(z)|^2 \leq \frac{1}{r^2} |z-a|^2|p(z)|^2.$$


Therefore,
\begin{align}\label{4.3, pol bound}
\int_{\mathbb{D} \setminus D(a,r)} |p(z)|^2 (1 - |b(z)|^2) \, dA(z)
&\leq \frac{1}{r^2} \int_{\mathbb{D} \setminus D(a,r)} |z-a|^2 |p(z)|^2 (1 - |b(z)|^2) \, dA(z) \nonumber \\
&\leq \frac{1}{r^2} \int_{\mathbb{D}} |z-a|^2 |p(z)|^2 (1 - |b(z)|^2) \, dA(z).
\end{align}

From \eqref{4.3, 27} and \eqref{4.3, pol bound}, we have
\begin{eqnarray*}\label{4.3 polynomial bound}
    \lVert p\rVert^2_{L^2(b)} &=& \int_{D(a,r)}|p(z)|^2(1-|b(z)|^2)dA(z)  + \int_{\mathbb{D} \setminus D(a,r)} |p(z)|^2(1- |b(z)|^2)dA(z) \nonumber\\
    &\leq& \left(\frac{C_{a,r,R}}{\delta r^2} +\frac{1}{r^2}\right)\lVert (z-a)p\rVert^2_{L^2(b)}.
\end{eqnarray*}
  
Set $C_a:=\left(\frac{C_{a,r,R}}{\delta r^2} +\frac{1}{r^2}\right)$, we have 
 $$\lVert p \rVert^2_{L^2(b)} \leq C_a \lVert (z-a)p \rVert^2_{L^2(b)}$$ for every polynomial $p$. 
 
\end{proof}

\begin{proposition}\label{Surjectivity}
    For any $\lambda \in \mathbb{D},$ the operator
    $$X_b- \lambda I: A(b) \to A(b)$$ is surjective.
\end{proposition}

\begin{proof}
For a given $\tilde{f} \in A(b)$, we need to find a $\tilde{g} \in A(b)$ such that $$(X_b- \lambda I)\tilde{g}=\tilde{f}.$$
For given $\tilde{f}, \tilde{g} \in A(b)$, by Proposition \ref{prop:integral-rep}, there exist $ g, u \in L^2(b)$ such that $$ \tilde{f}=S_bg\;\mbox{and}\;\tilde{g}=S_bu.$$
So, it is sufficient to show that there exists a $u \in L^2(b)$ such that $$(X_b- \lambda I)S_bu=S_b g.$$

Set $a = \overline{\lambda}$. By Lemma \ref{Lemma: Polynomial Bound}, there is a constant $C_a >0$ such that 
$$\lVert p\rVert_{L^2(b)}^2 \leq C_a \lVert (z-a)p \rVert_{L^2(b)}^2$$ for all polynomials $p$. 
Let $\mathcal{P}_b$ denote the closure of polynomials in $L^2(b)$. Therefore
 \begin{equation}\label{4.3, function bound}
     \lVert f \rVert^2_{L^2(b)} \leq C_a \lVert (z-a)f \rVert^2_{L^2(b)}
 \end{equation}
  for every $f \in \mathcal{P}_b.$

We denote   $(z-a)\mathcal{P}_b$ by $W_a$. It is easy to observe that $W_a$ is a closed subspace of $\mathcal{P}_b.$  
Fix $g \in \mathcal{P}_b.$ 
Let $\Lambda$ be a linear functional on $W_a$, defined by $$\Lambda((z-a)f)=\langle f,g \rangle_{L^2(b)}.$$ 
By Cauchy-Schwarz inequality, we get
$$|\Lambda((z-a)f)|^2= |\langle f,g \rangle_{L^2(b)}|^2 \leq \lVert f \rVert_{L^2(b)}^2 \lVert g \rVert_{L^2(b)}^2.$$
Using (\ref{4.3, function bound}), we have
$$|\Lambda((z-a)f)|^2\leq C_a \lVert g \rVert_{L^2(b)}^2 \lVert (z-a)f \rVert_{L^2(b)}^2.$$

This implies $\Lambda$ is a bounded linear functional on $W_a$. The linear functional $\Lambda$ extends to a bounded linear functional on $L^2(b)$. So, by the Riesz representation theorem, there is a unique $u \in L^2(b)$ such that
$$\Lambda(h)= \langle h,u \rangle_{L^2(b)}$$ 
for every $h \in L^2(b).$ So
 \begin{eqnarray*}
\langle (z-a)f, u \rangle_{L^2(b)}&=& \Lambda((z-a)f)\\
&=& \langle f,g \rangle_{L^2(b)}
\end{eqnarray*}
for every $f \in \mathcal{P}_b.$
Thus
$$\langle f, (\overline{z}-\lambda)u -g \rangle_{L^2(b)}= 0$$
for every $f \in \mathcal{P}_b.$

That is, $g-(\overline{z}-\lambda)u \in ({\mathcal{P}_b})^\perp.$

By \cite[Theorem 2.1]{MR3834828}, we get  
$$ S_bg =S_b((\overline{z}-\lambda)u).$$
By Theorem \ref{Int Rep X_bf Theorem}, we have 
\begin{equation*}\label{sbxb}
S_b((\overline{z}-\lambda)u)= (X_b- \lambda I)S_bu .
\end{equation*}
So, we get
\begin{eqnarray*}
S_bg &=&S_b((\overline{z}-\lambda)u)\\
&=& (X_b-\lambda I)S_bu.
\end{eqnarray*}
This completes the proof.

\end{proof}

\begin{theorem}
   For any $b \in (H^\infty)_1$, the operator $X_b$ is in the Cowen-Douglas class $B_1(\mathbb{D})$.
\end{theorem}

\begin{proof}
By Theorem \ref{density of bergman kernel}, Lemma \ref{X_b point spect} and Proposition \ref{Surjectivity}, we  conclude that, for any $b \in (H^\infty)_1$, $X_b \in B_1(\mathbb{D}).$ 
\end{proof}
 
A natural holomorphic section for the operator $X_b$ is $$\gamma_{X_b}(\omega) = k_{\bar{\omega}}, \quad \omega\in \mathbb{D}.$$
Therefore, in this case the computation of the curvature would eventually require explicit computation of the norm $\|k_\omega\|_{A(b)}^2$. However, the absence of an explicit formula of the norm on $A(b)$ makes computation of $\|k_\omega\|_{A(b)}^2$ difficult. When $b$ is a monomial, Zhu provided in \cite[Corollary~3.2]{MR1406688} an explicit formula for the inner product in $A(b)$.


For
\[
k_\omega(z)=\frac{1}{(1-z\overline{\omega})^2},
\]
the norm formula in \cite[Corollary~3.2]{MR1406688} yields
\begin{equation*}
\|k_\omega\|_{A(z^n)}^2
=
\frac{
1-|\omega|^2+
\frac{|\omega|^{2n}}{n}
\left((n+1)-(n-1)|\omega|^2\right)
}
{(1-|\omega|^2)^3}.
\end{equation*}
In particular,
\[
\|k_\omega\|_{A(z^n)}^2
=
\|k_{\overline{\omega}}\|_{A(z^n)}^2.
\]
Consequently,
\begin{align*}
\log\|k_\omega\|_{A(z^n)}^2
={}&
\log\left[
1-|\omega|^2+
\frac{|\omega|^{2n}}{n}
\left((n+1)-(n-1)|\omega|^2\right)
\right]
\nonumber\\
&\quad
-3\log(1-|\omega|^2).
\end{align*}

We obtain
\begin{align*}
&\frac{\partial^2}{\partial\omega\,\partial\overline{\omega}}
\log
\left[
1-|\omega|^2+
\frac{|\omega|^{2n}}{n}
\left((n+1)-(n-1)|\omega|^2\right)
\right]
\nonumber\\
={}&
\frac{
-1+n(n+1)|\omega|^{2n-2}
-\frac{(n-1)(n+1)^2}{n}|\omega|^{2n}
}
{
1-|\omega|^2+
\frac{|\omega|^{2n}}{n}
\left((n+1)-(n-1)|\omega|^2\right)
}
\nonumber\\
&\quad
-
\frac{
|\omega|^2
\left[
-1+(n+1)|\omega|^{2n-2}
-\frac{n^2-1}{n}|\omega|^{2n}
\right]^2
}
{
\left[
1-|\omega|^2+
\frac{|\omega|^{2n}}{n}
\left((n+1)-(n-1)|\omega|^2\right)
\right]^2
}.
\end{align*}
On the other hand,
\begin{equation*}
\frac{\partial^2}{\partial\omega\,\partial\overline{\omega}}
\left[-3\log(1-|\omega|^2)\right]
=
\frac{3}{(1-|\omega|^2)^2}.
\end{equation*}
By \eqref{curvature formula}, we get the expression of curvature of the line bundle associated with the operator $X_{z^n}, n \in \mathbb{N}$. We have
\begin{align*}\label{curvature:X_b}
\mathcal{K}_{X_{z^n}}(\omega)
={}&
\frac{\partial^2}{\partial\omega\,\partial\overline{\omega}}
\log\|\gamma_{X_{z^n}}(\omega)\|^2
\nonumber d\overline{\omega}\wedge d\omega\\
={}&
\frac{3}{(1-|\omega|^2)^2}  \;d\overline{\omega}\wedge d\omega
\nonumber\\
&+
\frac{
-1+n(n+1)|\omega|^{2n-2}
-\frac{(n-1)(n+1)^2}{n}|\omega|^{2n}
}
{
1-|\omega|^2+
\frac{|\omega|^{2n}}{n}
\left((n+1)-(n-1)|\omega|^2\right)
}  \;d\overline{\omega}\wedge d\omega
\nonumber\\
&-
\frac{
|\omega|^2
\left[
-1+(n+1)|\omega|^{2n-2}
-\frac{n^2-1}{n}|\omega|^{2n}
\right]^2
}
{
\left[
1-|\omega|^2+
\frac{|\omega|^{2n}}{n}
\left((n+1)-(n-1)|\omega|^2\right)
\right]^2
}     \;d\overline{\omega}\wedge d\omega.
\end{align*}

For $n=1$, 
\[
\|k_\omega\|^2_{A(z)}
=
\frac{1+|\omega|^2}{(1-|\omega|^2)^3}.
\]
Consequently,
\begin{eqnarray*}\label{n=1, X_b}
\mathcal{K}_{X_{z}}(\omega) &=& \frac{\partial^2}{\partial \omega \partial \bar{\omega}} \log \|\gamma_{X_z}(\omega)\|^2  \;d\overline{\omega}\wedge d\omega \nonumber\\
&=&
\frac{\partial^2}{\partial\omega\,\partial\overline{\omega}}
\left[
\log(1+|\omega|^2)
-3\log(1-|\omega|^2) 
\right] \;d\overline{\omega}\wedge d\omega
\nonumber\\
&=&
\left(\frac{1}{(1+|\omega|^2)^2}
+\frac{3}{(1-|\omega|^2)^2}\right) \;d\overline{\omega}\wedge d\omega.
\end{eqnarray*}

\begin{proposition}\label{Cor 1}
    Let $n>1$, then $X_z$ and $X_{z^n}$ are not unitarily equivalent.
\end{proposition}
\begin{proof}
    It is easy to observe that $\mathcal{K}_{X_{z}}(0) \neq \mathcal{K}_{X_{z^n}}(0)$ for $n>1$. Therefore, $X_z$ and $X_{z^n}$  are not unitarily equivalent.
\end{proof}

\begin{proposition}\label{Cor 2}
    For $n,m \geq 2$, operators $X_{z^m}$ and $ X_{z^n}$ are unitarily equivalent if and only if $m=n$.
\end{proposition}
\begin{proof}
    Consider the function
    
    \begin{align} \label{fn}
F_n(r)
={}&
-\frac{
-1+n(n+1)r^{n-1}
-\frac{(n-1)(n+1)^2}{n}r^n
}{
1-r+
\frac{r^n}{n}
\left((n+1)-(n-1)r\right)
}
\nonumber\\
&+
\frac{
r
\left[
-1+(n+1)r^{n-1}
-\frac{n^2-1}{n}r^n
\right]^2
}{
\left[
1-r+
\frac{r^n}{n}
\left((n+1)-(n-1)r\right)
\right]^2
}, \quad r\in [0,1).
\end{align}

Since $X_{z^m}$ and $ X_{z^n}$  are unitarily equivalent, so we get $$\mathcal{K}_{X_{z^m}}(\omega)=\mathcal{K}_{X_{z^n}}(\omega), \quad \omega \in \mathbb{D}.$$
Taking $r=|\omega|^2$, we get
\begin{equation}\label{curv condition r}
    F_m(r)=F_n(r), \quad 0 \leq r<1.
\end{equation}

We have
\begin{align*}
&\frac{d}{dr}
\left[
-\frac{
-1+n(n+1)r^{n-1}
-\frac{(n-1)(n+1)^2}{n}r^n
}{
1-r+
\frac{r^n}{n}
\left((n+1)-(n-1)r\right)
}
\right]
\nonumber\\
&=
-\frac{
\left[
n(n+1)(n-1)r^{n-2}
-(n-1)(n+1)^2r^{n-1}
\right]
\left[
1-r+
\frac{r^n}{n}
\left((n+1)-(n-1)r\right)
\right]
}{
\left[
1-r+
\frac{r^n}{n}
\left((n+1)-(n-1)r\right)
\right]^2
}
\nonumber\\
&\quad+
\frac{
\left[
-1+n(n+1)r^{n-1}
-\frac{(n-1)(n+1)^2}{n}r^n
\right]
\left[
-1+
r^{n-1}\left((n+1)-(n-1)r\right)
-\frac{n-1}{n}r^n
\right]
}{
\left[
1-r+
\frac{r^n}{n}
\left((n+1)-(n-1)r\right)
\right]^2
}.
\end{align*}
and

\begin{align*}
&\frac{d}{dr}
\left[
\frac{
r
\left[
-1+(n+1)r^{n-1}
-\frac{n^2-1}{n}r^n
\right]^2
}{
\left[
1-r+
\frac{r^n}{n}
\left((n+1)-(n-1)r\right)
\right]^2
}
\right]
\nonumber\\
&=
\frac{
\left[
-1+(n+1)r^{n-1}
-\frac{n^2-1}{n}r^n
\right]^2
}{
\left[
1-r+
\frac{r^n}{n}
\left((n+1)-(n-1)r\right)
\right]^2
}
\nonumber\\
&\quad+
\frac{
2r
\left[
-1+(n+1)r^{n-1}
-\frac{n^2-1}{n}r^n
\right]
\left[
(n+1)(n-1)r^{n-2}
-(n^2-1)r^{n-1}
\right]
}{
\left[
1-r+
\frac{r^n}{n}
\left((n+1)-(n-1)r\right)
\right]^2
}
\nonumber\\
&\quad-
\frac{
2r
\left[
-1+(n+1)r^{n-1}
-\frac{n^2-1}{n}r^n
\right]^2
\left[
-1+
r^{n-1}\left((n+1)-(n-1)r\right)
-\frac{n-1}{n}r^n
\right]
}{
\left[
1-r+
\frac{r^n}{n}
\left((n+1)-(n-1)r\right)
\right]^3
}.
\end{align*}

Differentiating both sides of \eqref{curv condition r} with respect to $r$ and taking the limit $r \longrightarrow 1$, we have
\[
\frac{2m^3-2m+1}{4}
=
\frac{2n^3-2n+1}{4}.
\]

Consequently, 

\[
(m-n)(m^2+mn+n^2-1)=0.
\]
Since $m,n\geq2$,
\[
m^2+mn+n^2-1>0.
\]
Therefore
\[
m=n.
\]
The converse part is trivial.
\end{proof}
By Proposition \ref{Cor 1} and Proposition \ref{Cor 2}, we get the following result. 

\begin{theorem}
  Let $m, n \in \mathbb{N}$. The operators $X_{z^m}$ and $ X_{z^n}$ are unitarily equivalent if and only if $m=n.$
\end{theorem}

Since $X_b$ and $Y_b^*$ belong to \(B_1(\mathbb{D})\), it is natural to ask whether these operators are unitarily equivalent. Since an explicit expression for the curvature of the associated Hermitian holomorphic line bundle for $X_b$ is not known for a general \(b\in (H^\infty)_1\), we investigate this question in the special case when $b$ is a monomial.
We now show that the operators $X_{z^n}$ and $Y_{z^m}^*$ are not unitarily equivalent for any $m,n\in \mathbb{N}$.

\begin{theorem}
    Let $n, m \in \mathbb{N}$, the operators $X_{z^n}$ and $Y_{z^m}^*$ are not unitarily equivalent.
\end{theorem}

\begin{proof}
Let $\mathcal{K}_{X_{z^n}}(\omega)-\mathcal{K}_{Y_{z^m}^*}(\omega)= \Delta(|\omega|^2)\, d\overline{\omega}\wedge d\omega$, where $$ \Delta(|\omega|^2)  = \left[ \frac{1}{(1-|\omega|^2)^2} + \frac{m^2 |\omega|^{2(m-1)}}{(1 - |\omega|^{2m})^2} - F_n(|\omega|^2)\right],$$
and  $F_n$ is defined in \eqref{fn}.

 Since  $F_n(|\omega|^2) \longrightarrow -\frac{1}{4}$ as $|\omega| \longrightarrow 1$, so
it is easy to observe that $\Delta(|\omega|^2) \longrightarrow \infty$ as $|\omega| \longrightarrow 1$. This implies that $\Delta(|\omega|^2)$ cannot be $0$ identically. Hence, the operators $X_{z^n}$ and $Y_{z^m}^*$ are not unitarily equivalent for any $m,n \in \mathbb{N}.$
\end{proof}

A complete characterization of the unitary equivalence of the operators $X_b$ for general $b\in (H^\infty)_1$ remains an open problem.
Since $X_b\in B_1(\mathbb{D})$ and the reproducing kernel functions of Bergman space determine a natural holomorphic section of its associated line bundle, this problem is closely related to obtaining an explicit description of the norms $||k_\omega||_{A(b)}$, $\omega\in\mathbb{D}$. The preceding results for monomials illustrate how such a formula leads to curvature computations and unitary equivalence of these operators. Thus, a better understanding of the norms of the reproducing kernel functions of the Bergman space in sub-Bergman spaces may provide a natural approach to the unitary classification of the operators $X_b$.

\vspace{.4cm}

\noindent \textbf{Acknowledgments} 
The authors sincerely thank Professor Gadadhar Misra for his insightful feedback and valuable suggestions on this paper.
The research of the second author is supported by the Post-Doctoral Fellowship funded under DAE plan project RIN 4001 (NISER Bhubaneswar), Govt. of India.

\end{document}